\documentclass{amsart}

\usepackage[T1]{fontenc}
\usepackage{lmodern}
\usepackage{amssymb,mathtools}
\usepackage{microtype}
\usepackage[alphabetic,nobysame]{amsrefs}
\usepackage{mathrsfs}
\usepackage{needspace}
\usepackage{hyperref}
\hypersetup{hidelinks,
  pdftitle={Preservation of Module Properties under Localization and the Prime Ideal Theorem},
  pdfauthor={Ryoya Ando},
  pdfkeywords={Prime ideal theorem, localization, Boolean power}}

\theoremstyle{definition}
\newtheorem{defi}{Definition}[section]
\newtheorem{rem}[defi]{Remark}
\theoremstyle{plain}
\newtheorem{thm}[defi]{Theorem}
\newtheorem{prop}[defi]{Proposition}
\newtheorem{lem}[defi]{Lemma}
\newtheorem{cor}[defi]{Corollary}
\theoremstyle{definition}
\newtheorem{question}[defi]{Question}
\newtheorem{example}[defi]{Example}
\newtheorem{defprop}[defi]{Definition--Proposition}

\newcommand{\Spec}{\operatorname{Spec}}
\newcommand{\Reg}{\operatorname{Reg}}
\newcommand{\Ann}{\operatorname{Ann}}
\newcommand{\Loc}{\mathrm{Loc}}
\newcommand{\PIT}{\mathrm{PIT}}

\newcommand{\Q}{\operatorname{Q}}
\newcommand{\Ftwo}{\mathbb F_{2}}
\newcommand{\Hom}{\operatorname{Hom}}

\let\bar\overline

\newcommand{\Trans}{\operatorname{Trans}}
\newcommand{\Pres}{\operatorname{Pres}}
\newcommand{\RadAnn}{\mathrm{RadAnn}}
\newcommand{\colim}{\varinjlim}
\title[Localization and the Prime Ideal Theorem]{Preservation of Module Properties under Localization and the Prime Ideal Theorem}
\author{Ryoya Ando}
\address{Beyont Ltd., Chiyoda, Japan.}
\email{r\_ando@skillupai.com}
\email{6122701@alumni.tus.ac.jp}
\date{}
\subjclass[2020]{13B30 (Primary), 03E25, 13C12 (Secondary).}
\keywords{Prime ideal theorem, localization, Boolean power, torsion-free module, total quotient ring}

\begin{document}

\begin{abstract}
We investigate the role of the prime ideal theorem (PIT) in the preservation of module properties under localization over Zermelo–Fraenkel set theory (ZF). For properties satisfying local detection under PIT and invariance under Boolean powers, we prove that preservation under localization at prime ideals implies preservation under arbitrary localization for every ring if and only if either PIT holds or the property is universally preserved under arbitrary localization. The analogous result holds for principal localizations. Using obstruction modules, we establish algebraic criteria for the hypotheses of this theorem and obtain characterizations of PIT in terms of torsion-freeness, divisibility, faithfulness, and having a radical annihilator. We further characterize the preservation of torsion-freeness and divisibility under localization by the canonical homomorphism between total quotient rings. Finally, we construct in ZF a ring whose principal localizations are all classical rings but whose localization at a certain prime ideal is not. This yields a property for which the transfer assertion for principal localizations is provable in ZF, whereas its counterpart for arbitrary localizations is equivalent to PIT.
\end{abstract}
\maketitle

\section{Introduction}\label{sec:intro}
Throughout, rings are commutative with identity,
and multiplicative subsets may contain $0$.
Preservation of properties of rings and modules under localization is a basic problem in commutative algebra. For example, flatness is preserved under arbitrary localization, whereas torsion-freeness need not be. Here an $A$-module is called torsion-free if every regular element (non-zero-divisor) of $A$ acts injectively on it.

Consider the following question. Suppose that a ring $A$ has the property that for every torsion-free $A$-module $M$ and every prime ideal $\mathfrak p$, the module $M_{\mathfrak p}$ is torsion-free over $A_{\mathfrak p}$. Does it follow that for every torsion-free $A$-module $M$ and every multiplicative subset $S\subset A$, the module $S^{-1}M$ is torsion-free over $S^{-1}A$? In ZFC, the answer is affirmative, since torsion-freeness can be detected by localization at prime ideals.

We show that, over Zermelo--Fraenkel set theory (ZF), an affirmative answer to this question for all rings is equivalent to the assertion that every nonzero commutative ring has a prime ideal (the prime ideal theorem, abbreviated PIT). Analogous equivalences hold if arbitrary localization is restricted to principal localization (localization at the powers of a single element), or if torsion-freeness is replaced by divisibility or faithfulness (Corollary~\ref{cor:examples-PIT}).

More generally, let $\mathcal P$ be a property of pairs consisting of a ring $A$ and an $A$-module $M$. For $\lambda\in\{\mathrm{pr},\mathrm{all}\}$, let $\Trans_\lambda(\mathcal P)$ denote the assertion that, for every ring $A$, preservation of $\mathcal P$ under localization at prime ideals implies its preservation under principal or arbitrary localization, respectively. Both preservation conditions concern all $A$-modules satisfying $\mathcal P$. Let $\Pres_\lambda(\mathcal P)$ denote the assertion that $\mathcal P$ is preserved under the corresponding localizations for every ring and every module satisfying $\mathcal P$ (see Section~\ref{sec:general} for precise definitions).

Our main theorem (Theorem~\ref{thm:main}) asserts that, if $\mathcal P$ satisfies the following two conditions, then, over ZF,
\[
 \Trans_\lambda(\mathcal P)\iff\PIT\lor\Pres_\lambda(\mathcal P)
 \qquad(\lambda\in\{\mathrm{pr},\mathrm{all}\}).
\]
The first condition is that, under PIT, if $\mathcal P$ holds after localization at every prime ideal, then it holds for the original pair. The second is that $\mathcal P$ is invariant under Boolean powers with respect to nonzero Boolean rings. In particular, if a counterexample to preservation of $\mathcal P$ under principal localization can be constructed in ZF, then both $\Trans_{\mathrm{pr}}(\mathcal P)$ and $\Trans_{\mathrm{all}}(\mathcal P)$ are equivalent to PIT. By contrast, for properties preserved under arbitrary localization, such as flatness, both assertions hold in ZF alone.

We introduce obstruction modules to obtain the first condition. To prove that $\Trans_\lambda(\mathcal P)$ implies $\PIT\lor\Pres_\lambda(\mathcal P)$, we use Boolean powers. When PIT fails, a counterexample to preservation of $\mathcal P$ under the relevant localization gives rise to one over a ring without prime ideals, where preservation under localization at prime ideals holds vacuously. For Boolean powers, see \cite{Burris1975}; for their ring-theoretic and choice-free constructions, see \cite{BMMO2015,BCMO2023}. We show that properties expressed by implications concerning the vanishing of kernels, cokernels, and images of certain homomorphisms between finite direct sums satisfy both hypotheses and admit obstruction modules (Theorem~\ref{thm:matrix}).

For a ring $A$ and a multiplicative subset $S\subset A$, we show that the following conditions are equivalent over ZF: torsion-freeness is preserved under localization at $S$; divisibility is preserved under localization at $S$; and the natural map
\[
 S^{-1}\Q(A)\longrightarrow\Q(S^{-1}A)
\]
between total quotient rings is an isomorphism (Corollary~\ref{cor:regular-comparison}). This follows from a more general result on the action of elements of prescribed multiplicative subsets (Theorem~\ref{thm:T-comparison}) and yields a ring-theoretic characterization of PIT (Corollary~\ref{cor:quotient}). We also construct in ZF a ring over which torsion-freeness is preserved under every principal localization but not under localization at a certain prime ideal (Proposition~\ref{prop:principal-counterexample}). Using this example, we obtain a property $\mathcal P$ satisfying the hypotheses of the main theorem such that
\[
 \mathrm{ZF}\vdash\Trans_{\mathrm{pr}}(\mathcal P),\qquad
 \mathrm{ZF}\vdash\bigl(\Trans_{\mathrm{all}}(\mathcal P)\iff\PIT\bigr)
\]
(Theorem~\ref{thm:separate-transfer}). Thus all three possible combinations of truth values of $\Pres_{\mathrm{pr}}(\mathcal P)$ and $\Pres_{\mathrm{all}}(\mathcal P)$ are realized: both hold for flatness, neither holds for torsion-freeness, and only $\Pres_{\mathrm{pr}}(\mathcal P)$ holds for the property just constructed. The latter property is defined by requiring a condition after every principal localization, so its preservation under principal localization is built into the definition; the substance of Theorem~\ref{thm:separate-transfer} lies in Proposition~\ref{prop:principal-counterexample}. We ask whether the same separation can occur for a natural module property (Question~\ref{q:natural-separation}).

Over ZF, PIT is equivalent to its restriction to nonzero Boolean rings (the Boolean prime ideal theorem, BPIT), and follows from the axiom of choice (AC). By the result of Halpern and L\'evy \cite{HalpernLevy1971}, BPIT does not imply AC (in the sense of relative consistency). Thus PIT is strictly weaker than AC. In contrast, Krull's theorem that every nonzero ring has a maximal ideal is equivalent to AC \cite{Hodges}. For the relations among these choice principles, see \cite{Herrlich,HowardRubin,Halbeisen2019}; for the relation between PIT and general separation principles, see the preliminary announcement of Scott \cite{Scott1954}, as well as Banaschewski and Ern\'e \cite{BanaschewskiErne1993} and Ern\'e \cite{Erne1997,Erne2000}. The relation between ring-theoretic assertions and PIT has also been studied by Banaschewski \cite{Banaschewski2011} in connection with pm-rings and Gelfand rings. Blass \cite{Blass1983}*{Theorem~3} characterizes AC by the vanishing of the first cohomology $H^1(X,G)$ (in the sense of Giraud) for every discrete space $X$ and every abelian group $G$.

Our results are related to constructive commutative algebra. There, local-global principles are usually formulated for localizations at finitely many comaximal elements; such concrete local-global principles are proved without choice, and the corresponding principles for localizations at prime ideals are regarded as their abstract counterparts \cite{LombardiQuitte2015}. Dynamical methods extract constructive content from proofs that use prime ideals \cite{CoquandLombardi2006}, and the internal language of toposes provides another choice-free approach to local properties \cite{Blechschmidt2017}. From the viewpoint of ZF, Proposition~\ref{prop:local-detection} shows that several abstract local-global principles are equivalent to PIT, while Theorem~\ref{thm:main} identifies precisely how transfer of preservation under localization depends on PIT for properties satisfying its hypotheses. By contrast, detection by finitely many comaximal principal localizations holds in ZF for properties covered by Theorem~\ref{thm:matrix} (Remark~\ref{rem:comaximal}).

For torsion-free and divisible modules defined in terms of the action of regular elements, see \cite{Levy1963}; for divisibility with respect to prescribed multiplicative subsets and localization, see \cite{AngeleriHerberaTrlifaj2005}. For the preservation of torsion-freeness and divisibility under localization in the Noetherian case, see \cite{EpsteinYao2012}; for the preservation of torsion-freeness without the Noetherian hypothesis, see \cite{AndoSemi2026,Ando2026}. For localizations of rings that coincide with their total quotient rings, see \cite{KlinglerMcGovern2019}; for the relation between total quotient rings and localization in the context of sheaves of meromorphic functions, see Kleiman \cite{Kleiman1979}.

Throughout the remainder of the paper we work in ZF unless otherwise stated.

Section~\ref{sec:general} relates PIT to local detection and introduces obstruction modules. In Section~\ref{sec:boolean} we construct Boolean powers and prove the main theorem. Section~\ref{sec:matrix} gives algebraic sufficient conditions for its hypotheses and applies them to specific module properties. Section~\ref{sec:fixed-main} characterizes preservation under localization in terms of total quotient rings. Section~\ref{sec:principal} compares the assertions for principal and arbitrary localizations.

\Needspace{5\baselineskip}
\section{Local detection and obstruction modules}\label{sec:general}
\begin{defi}\label{def:pit}
$\PIT$ is the assertion that $\Spec A\ne\emptyset$ for every nonzero ring $A$.
\end{defi}

By passing to quotient rings, PIT is equivalent to the assertion that every proper ideal is contained in a prime ideal.
A ring is called Boolean if $r^2=r$ for every element $r$.
Over ZF, PIT is equivalent to its restriction to Boolean rings (BPIT) \cite{Herrlich,HowardRubin,BanaschewskiErne1993}.
It is also equivalent to Krull's separation lemma: if $I$ is an ideal and $S$ is a multiplicative subset with $I\cap S=\emptyset$, then there is a prime ideal containing $I$ and disjoint from $S$.
Indeed, applying PIT to the nonzero ring $S^{-1}(A/I)$ gives the separation lemma; conversely, take $I=0$ and $S=\{1\}$. For the relation between this lemma and BPIT, see \cite{BanaschewskiErne1993}.

The following familiar local criteria are equivalent to PIT over ZF.

\begin{prop}\label{prop:local-detection}
The following are equivalent over ZF.
\begin{enumerate}
\item\label{item:detection-pit} $\PIT$ holds.
\item\label{item:detection-zero} For every ring $A$ and every $A$-module $M$, if $M_{\mathfrak p}=0$ for all $\mathfrak p\in\Spec A$, then $M=0$.
\item\label{item:detection-iso} For every ring $A$ and every homomorphism $f:M\to N$ of $A$-modules, if all $f_{\mathfrak p}$ are isomorphisms, then so is $f$.
\item\label{item:detection-exact} For every ring $A$ and every complex $C^\bullet$ of $A$-modules, if all $C^\bullet_{\mathfrak p}$ are exact, then so is $C^\bullet$.
\item\label{item:detection-flat} For every ring $A$ and every $A$-module $M$, if all $M_{\mathfrak p}$ are flat over $A_{\mathfrak p}$, then $M$ is flat over $A$.
\item\label{item:detection-reduced} For every ring $A$, if all $A_{\mathfrak p}$ are reduced, then so is $A$.
\end{enumerate}
\end{prop}
\begin{proof}
(i) $\Rightarrow$ (ii): Suppose $M\ne0$ and take $0\ne x\in M$.
There is a prime ideal $\mathfrak p$ containing the annihilator $\Ann_A(x)$, and $x/1\ne0$ in $M_{\mathfrak p}$.

(ii) $\Rightarrow$ (iii), (iv): Localization is exact, so
\[
 \begin{aligned}
 (\ker f)_{\mathfrak p}&\simeq\ker(f_{\mathfrak p}),&
 (\operatorname{coker}f)_{\mathfrak p}&\simeq\operatorname{coker}(f_{\mathfrak p}),\\
 H^n(C^\bullet)_{\mathfrak p}&\simeq H^n(C^\bullet_{\mathfrak p}).
 \end{aligned}
\]
Apply (ii). Conversely, applying (iii) to $0\to M$, or (iv) to the complex consisting of $M$ in a single degree, gives (ii).

(ii) $\Rightarrow$ (v): For every injective homomorphism $u:L\to N$, the kernel of $u\otimes_A M$ vanishes after localization at every prime ideal. By (ii), $u\otimes_A M$ is injective, so $M$ is flat.

(ii) $\Rightarrow$ (vi): Let $a\in A$ be nilpotent. If all $A_{\mathfrak p}$ are reduced, then $a/1=0$ in each of them, so $(aA)_{\mathfrak p}=0$ for every $\mathfrak p$. By (ii), $a=0$.

Finally, we show that each of (ii), (v), and (vi) implies (i).
Suppose PIT fails and take a ring $R$ with $R\ne0$ and $\Spec R=\emptyset$.
Applying (ii) to $M=R$ gives a contradiction. Further, if $A=R[X]$ and $M=A/XA$, then $\Spec A=\emptyset$ but $M$ is not flat. Indeed, multiplication by $X$ on $A$ is injective, whereas tensoring with $M$ gives the zero map $M\to M$. Thus (v) fails.
Similarly, if $A=R[\varepsilon]/(\varepsilon^2)$, then $\Spec A=\emptyset$ but $0\ne\varepsilon\in A$ is nilpotent, so (vi) fails.
\end{proof}

We write $\mathcal P(A,M)$ for a property of a pair consisting of a ring $A$ and an $A$-module $M$, and assume throughout that it is invariant under isomorphisms of such pairs. We take $\mathcal P$ to be given by a formula $\varphi(A,M)$ in the language of set theory without parameters, and we assume that ZF proves its invariance under isomorphisms. Then $\Loc^{\mathcal P}_{\ast}(A)$, $\Trans_\lambda(\mathcal P)$, and $\Pres_\lambda(\mathcal P)$ defined below are again formulas of set theory, and quantification over all rings and all modules is quantification over sets. Accordingly, every general result below concerning an unspecified property $\mathcal P$ is a theorem schema, consisting of one theorem for each formula $\varphi$. Its hypotheses, such as the conditions (LD) and (BP) introduced below and the existence of obstruction modules, are metatheoretic conditions on $\varphi$: they assert that certain sentences are provable in ZF or in ZF+PIT, not that they hold in a given model. Examples include flatness of $M$ over $A$, the annihilator $\Ann_A(M)$ being a radical ideal, and reducedness of $A$.

\begin{defi}\label{def:general-loc}
For a ring $A$, write $\Loc^{\mathcal P}_{\Spec}(A)$ if, for every $A$-module $M$ satisfying $\mathcal P(A,M)$, the property $\mathcal P(A_{\mathfrak p},M_{\mathfrak p})$ holds for all $\mathfrak p\in\Spec A$.
For a multiplicative subset $S\subset A$, write $\Loc^{\mathcal P}_S(A)$ if $\mathcal P(S^{-1}A,S^{-1}M)$ holds for every $A$-module $M$ satisfying $\mathcal P(A,M)$.
Write $\Loc^{\mathcal P}_{\mathrm{pr}}(A)$ if $\Loc^{\mathcal P}_S(A)$ holds for $S=\{1,s,s^2,\ldots\}$ for every $s\in A$, and write $\Loc^{\mathcal P}_{\mathrm{all}}(A)$ if it holds for every multiplicative subset $S\subset A$.
\end{defi}

For $\lambda\in\{\mathrm{pr},\mathrm{all}\}$, write
\begin{align*}
 \Trans_\lambda(\mathcal P)&:\quad\forall A\quad
  (\Loc^{\mathcal P}_{\Spec}(A)\implies\Loc^{\mathcal P}_{\lambda}(A)),\\
 \Pres_\lambda(\mathcal P)&:\quad\forall A\quad\Loc^{\mathcal P}_{\lambda}(A),
\end{align*}
where $A$ ranges over all rings. The symbols $\Trans$ and $\Pres$ stand for transfer and preservation, respectively.

Consider the following condition on $\mathcal P$.
\begin{description}
\item[(LD)] The theory ZF+PIT proves that, for every ring $A$ and every $A$-module $M$,
\[
 \left[
 \forall\mathfrak p\in\Spec A,\quad
 \mathcal P(A_{\mathfrak p},M_{\mathfrak p})
 \right]
 \implies \mathcal P(A,M).
\]
\end{description}
Here (LD) stands for local detection. Thus (LD) is a condition on the formula defining $\mathcal P$, in the sense explained above.

\begin{prop}\label{prop:formal-transfer}
Suppose that ZF proves that, for every ring $A$ and every $A$-module $M$, the property $\mathcal P$ satisfies
\[
\mathcal P(A_{\mathfrak p},M_{\mathfrak p})
\quad(\forall\mathfrak p\in\Spec A)
\quad\Longrightarrow\quad
\mathcal P(A,M).
\tag{$\ast$}
\]
Then, in ZF, for every ring $A$,
\[
 \Loc^{\mathcal P}_{\Spec}(A)\Longrightarrow
 \Loc^{\mathcal P}_{\mathrm{all}}(A).
\]
\end{prop}
\begin{proof}
Suppose $\Loc^{\mathcal P}_{\Spec}(A)$ holds. Take an $A$-module $M$ satisfying $\mathcal P(A,M)$ and a multiplicative subset $S\subset A$.
For every $\mathfrak q\in\Spec(S^{-1}A)$, let $\mathfrak p$ be its contraction to $A$. Then
\[
 ((S^{-1}A)_{\mathfrak q},(S^{-1}M)_{\mathfrak q})
 \simeq(A_{\mathfrak p},M_{\mathfrak p}).
\]
Thus $\mathcal P(S^{-1}A,S^{-1}M)$ follows from $\Loc^{\mathcal P}_{\Spec}(A)$ and ($\ast$).
\end{proof}

Proposition~\ref{prop:formal-transfer} holds without PIT. We now give a sufficient condition for $\mathcal P$ to satisfy (LD).

\begin{defprop}\label{prop:obstruction}
Let $\mathcal P$ be a property. Suppose that a formula of set theory defines an assignment (a class function) sending each pair $(A,M)$ to an $A$-module $D_{\mathcal P}(A,M)$, and that ZF proves the following conditions for every pair:
\begin{align}
 \mathcal P(A,M)&\iff D_{\mathcal P}(A,M)=0,\label{eq:D1}\\
 \mathcal P(A_{\mathfrak p},M_{\mathfrak p})&\implies D_{\mathcal P}(A,M)_{\mathfrak p}=0
 \quad(\mathfrak p\in\Spec A).\label{eq:D2}
\end{align}
We call each $D_{\mathcal P}(A,M)$ an \emph{obstruction module} for $\mathcal P$.
If such an assignment exists, the following hold.
\begin{enumerate}
\item The property $\mathcal P$ satisfies (LD).
\item ZF proves the following: if, for some ring $A$, $\Loc^{\mathcal P}_{\Spec}(A)$ holds but $\Loc^{\mathcal P}_{\mathrm{all}}(A)$ fails, then there exist a localization $B=S^{-1}A$ and a quotient ring $R$ of $B$ such that $R\ne0$ and $\Spec R=\emptyset$.
\end{enumerate}
\end{defprop}
\begin{proof}
(i) follows from Proposition~\ref{prop:local-detection} and \eqref{eq:D1}, \eqref{eq:D2}.
For (ii), take $M,S$ such that $\mathcal P(A,M)$ holds but $\mathcal P(S^{-1}A,S^{-1}M)$ fails, and set $B=S^{-1}A$ and $N=S^{-1}M$. Put $D=D_{\mathcal P}(B,N)$. Then $D\ne0$, and the correspondence of prime ideals used in the proof of Proposition~\ref{prop:formal-transfer}, together with \eqref{eq:D2}, gives $D_{\mathfrak q}=0$ for every $\mathfrak q\in\Spec B$. Take $0\ne d\in D$ and put $R=B/\Ann_B(d)$. Then $R\ne0$ and $\Spec R=\emptyset$: if a prime ideal $\mathfrak q$ of $B$ contained $\Ann_B(d)$, then $d/1\ne0$ in $D_{\mathfrak q}$, a contradiction.
\end{proof}

No functoriality is assumed for the assignment of obstruction modules. Part~(ii) is not used below. It refines the easy direction of the main theorem (Theorem~\ref{thm:main}) for properties admitting obstruction modules: a failure of transfer at a single ring $A$ yields, without the use of Boolean powers, an explicit nonzero ring without prime ideals, namely a quotient ring of a localization of $A$.

\section{Boolean powers and the main theorem}\label{sec:boolean}
When PIT fails, we seek to construct a counterexample over a ring without prime ideals from a counterexample to preservation under localization. For this purpose, we use Boolean powers \cite{BMMO2015}*{Definition~2.4}. Since the Stone representation theorem is equivalent to BPIT over ZF \cite{BezhanishviliHolliday2020}, it cannot be used under the negation of BPIT. We therefore construct Boolean powers as directed colimits of finite products and examine their behavior under localization.

A Boolean algebra is a complemented bounded distributive lattice. A Boolean ring $R$ can naturally be regarded as a Boolean algebra via
\[
 e\wedge f=ef,\qquad
 e\vee f=e+f-ef,\qquad
 \neg e=1-e.
\]
The order relation is given by $e\le f\iff ef=e$. We identify Boolean rings with their corresponding Boolean algebras when convenient.

Let $R$ be a nonzero Boolean ring. For a finite Boolean subalgebra $E$ of $R$ containing $0,1$, write $\operatorname{At}(E)$ for the set of atoms (minimal nonzero elements) of $E$. Since every finitely generated Boolean algebra is finite, the finite Boolean subalgebras form a directed set under inclusion. The atoms are pairwise orthogonal and sum to $1$.
\begin{defi}\label{def:bp}
Let $A$ be a ring and $M$ an $A$-module. For a nonzero Boolean ring $R$ and a finite Boolean subalgebra $E$ containing $0,1$, put
\[
 A^{\operatorname{At}(E)}
 :=\prod_{e\in\operatorname{At}(E)}A,\qquad
 M^{\operatorname{At}(E)}
 :=\prod_{e\in\operatorname{At}(E)}M.
\]
For $E\subseteq E'$, let $\pi_{E'E}:\operatorname{At}(E')\to\operatorname{At}(E)$ send each atom $e'$ to the unique atom $e$ with $e'\le e$. The transition maps are defined by precomposition with $\pi_{E'E}$. Define the colimits over all finite Boolean subalgebras of $R$ containing $0,1$ by
\[
 A[R]:=\colim_E A^{\operatorname{At}(E)},\qquad
 M[R]:=\colim_E M^{\operatorname{At}(E)}.
\]
Then $M[R]$ is naturally an $A[R]$-module. We call $A[R]$ the \emph{Boolean power} of $A$ with respect to $R$, and use the same terminology for $M[R]$.
\end{defi}

Every atom of $E$ has an atom of $E'$ below it whenever $E\subseteq E'$, so the transition maps are injective. The ring $A[R]$ is naturally an $A$-algebra, and the constant tuples give embeddings of $A$ and $M$ into $A[R]$ and $M[R]$, respectively. Note that $A[R]$ need not be an $R$-algebra (for example, when $A=\mathbb Z$).

Directed colimits can be constructed in ZF as quotients of disjoint unions. Any finite collection of elements can be represented over a common finite Boolean subalgebra, since finite choice is available in ZF.

For a choice-free construction of Boolean powers, see \cite{BCMO2023}*{Section~2, in particular Remark~2.10}. The above construction for rings agrees with the construction as a quotient of a polynomial ring in \cite{BMMO2015}*{Definition~2.4}. Indeed, send the variable $x_r$ representing an idempotent in that reference to the element represented over a finite Boolean subalgebra containing $r$ by $1$ on the atoms below $r$ and $0$ on the remaining atoms. This gives a homomorphism from the quotient ring to $A[R]$. Conversely, the idempotents corresponding to the atoms of each finite Boolean subalgebra $E$ are pairwise orthogonal and sum to $1$, giving a homomorphism from $A^{\operatorname{At}(E)}$ to the quotient ring. These homomorphisms are compatible with refinement, and the induced homomorphism from the colimit is inverse to the first homomorphism.

\begin{lem}\label{lem:bp-basic}
Let $R$ be a nonzero Boolean ring, $A$ a ring, and $M$ an $A$-module. The following hold in ZF.
\begin{enumerate}
\item If $A\ne0$, then $A[R]\ne0$.
\item If $\Spec R=\emptyset$, then $\Spec A[R]=\emptyset$.
\item For a multiplicative subset $S\subset A$, there are natural isomorphisms
\[
 S^{-1}(A[R])\simeq (S^{-1}A)[R],\qquad
 S^{-1}(M[R])\simeq (S^{-1}M)[R].
\]
On the left-hand sides we invert the image of $S$ in $A[R]$.
\end{enumerate}
\end{lem}
\begin{proof}
(i) follows from the injectivity noted above. For (ii), we prove the contrapositive. Let $\mathfrak q\in\Spec A[R]$. For $r\in R\setminus\{0,1\}$, put $E_r=\{0,1,r,1-r\}$. Then $\operatorname{At}(E_r)=\{r,1-r\}$. Let $\widetilde r$ be the image in $A[R]$ of the element of $A^{\operatorname{At}(E_r)}$ whose $r$-component is $1$ and whose $(1-r)$-component is $0$. Put $\widetilde 0=0$ and $\widetilde 1=1$. Comparing components over the finite Boolean subalgebra generated by $r,t$ gives
\[
 \widetilde{rt}=\widetilde r\widetilde t,\qquad
 \widetilde{1-r}=1-\widetilde r.
\]
Since the only idempotents of the integral domain $A[R]/\mathfrak q$ are $0,1$, we obtain a unital homomorphism of Boolean rings
\[
 R\longrightarrow\Ftwo,\qquad
 r\longmapsto
 \begin{cases}
  0 & (\widetilde r\in\mathfrak q),\\
  1 & (\widetilde r\notin\mathfrak q).
 \end{cases}
\]
(The map also preserves addition, since addition in a Boolean ring is determined by multiplication and complementation.) Hence $\Spec R\ne\emptyset$.

(iii) follows because localization commutes with finite products and directed colimits. Both facts hold in ZF: for finite products, take the product of finitely many denominators as a common denominator; for directed colimits, use the facts that every element of a colimit is represented at some stage and that an element vanishes in the colimit if and only if it vanishes at some later stage.
\end{proof}

\begin{lem}\label{lem:bp-flat}
In ZF there is a natural isomorphism $A[R]\otimes_A M\simeq M[R]$, and $A[R]$ is faithfully flat over $A$. In particular, $M$ is flat over $A$ if and only if $M[R]$ is flat over $A[R]$.
\end{lem}
\begin{proof}
The first isomorphism follows because tensor products commute with colimits and finite direct sums. As a directed colimit of finite free $A$-modules, $A[R]$ is flat over $A$, and since $M\to M[R]$ is injective for every $A$-module $M$, it is faithfully flat. Preservation of flatness follows by base change. Conversely, suppose $M[R]$ is flat, and let $u:U\to V$ be an injective homomorphism of $A$-modules. Then $A[R]\otimes_A u$ is injective, and by flatness of $M[R]$ over $A[R]$, so is
\[
 (A[R]\otimes_A u)\otimes_{A[R]}M[R].
\]
Under the canonical identifications, this map is $A[R]\otimes_A(u\otimes_A M)$. Put $K=\ker(u\otimes_A M)$. By flatness of $A[R]$ over $A$, we have $A[R]\otimes_A K=0$. Since $K\to K[R]\simeq A[R]\otimes_A K$ is injective, $K=0$. Thus $M$ is flat.
\end{proof}

We now prove the main theorem. Consider the following condition on a property $\mathcal P$.
\begin{description}
\item[(BP)] The theory ZF proves that, for every nonzero Boolean ring $R$, every ring $A$, and every $A$-module $M$,
\[
 \mathcal P(A,M)
 \iff
 \mathcal P(A[R],M[R]).
\]
\end{description}
Here (BP) stands for Boolean power.

\Needspace{7\baselineskip}
\begin{thm}\label{thm:main}
Suppose that $\mathcal P$ satisfies (LD) and (BP). Then, for $\lambda\in\{\mathrm{pr},\mathrm{all}\}$,
\[
 \mathrm{ZF}\vdash\bigl(\Trans_\lambda(\mathcal P)\iff \PIT\lor\Pres_\lambda(\mathcal P)\bigr).
\]
\end{thm}
\begin{proof}
We argue in ZF. If PIT holds, then the local detection implication in (LD) holds, and the proof of Proposition~\ref{prop:formal-transfer} gives $\Trans_{\mathrm{all}}(\mathcal P)$. Moreover, $\Pres_\lambda(\mathcal P)$ clearly implies $\Trans_\lambda(\mathcal P)$.

Conversely, suppose that both PIT and $\Pres_\lambda(\mathcal P)$ fail. By the equivalence of PIT and BPIT, take a nonzero Boolean ring $R$ with $\Spec R=\emptyset$. Since $\Pres_\lambda(\mathcal P)$ fails, take a ring $A$, an $A$-module $M$, and a multiplicative subset $S\subset A$ such that
\[
 \mathcal P(A,M),\qquad \neg\mathcal P(S^{-1}A,S^{-1}M).
\]
If $\lambda=\mathrm{pr}$, take $S$ generated by a single element. Put $B=A[R]$ and $N=M[R]$. By Lemma~\ref{lem:bp-basic}(ii), $\Spec B=\emptyset$, so $\Loc^{\mathcal P}_{\Spec}(B)$ holds vacuously. On the other hand, by (BP) and part (iii) of the same lemma,
\[
 \mathcal P(B,N),\qquad \neg\mathcal P(S^{-1}B,S^{-1}N).
\]
Thus $\Loc^{\mathcal P}_\lambda(B)$ fails, and hence so does $\Trans_\lambda(\mathcal P)$.
\end{proof}

\begin{rem}\label{rem:main-weaker}
The proof uses (LD) only under PIT and (BP) only for nonzero Boolean rings $R$ with $\Spec R=\emptyset$. Hence the conclusion of Theorem~\ref{thm:main} remains valid if (BP) is replaced by the weaker condition that ZF proves $\mathcal P(A,M)\iff\mathcal P(A[R],M[R])$ for every nonzero Boolean ring $R$ without prime ideals, every ring $A$, and every $A$-module $M$. Since Theorem~\ref{thm:main} is a theorem schema, it yields, for each formula $\varphi$ defining a property satisfying the hypotheses, a single theorem of ZF.
\end{rem}

\begin{cor}\label{cor:ordinary-counterexample}
Suppose that $\mathcal P$ satisfies (LD) and (BP). If ZF proves the existence of a ring $A$, an $A$-module $M$, and an element $s\in A$ such that
\[
 \mathcal P(A,M),\qquad \neg\mathcal P(A_s,M_s),
\]
then
\[
 \mathrm{ZF}\vdash\bigl(\PIT\iff\Trans_{\mathrm{all}}(\mathcal P)\iff\Trans_{\mathrm{pr}}(\mathcal P)\bigr).
\]
In particular, if an assignment of obstruction modules $D_{\mathcal P}$ for $\mathcal P$ exists, the hypothesis (LD) is redundant, and the existence of the above counterexample is equivalent to the existence of $A,M,s$ satisfying
\[
 D_{\mathcal P}(A,M)=0,\qquad
 D_{\mathcal P}(A_s,M_s)\ne0.
\]
\end{cor}
\begin{proof}
The counterexample shows that neither $\Pres_{\mathrm{pr}}(\mathcal P)$ nor $\Pres_{\mathrm{all}}(\mathcal P)$ holds, so the result follows from Theorem~\ref{thm:main}. The assertion concerning obstruction modules follows from Definition--Proposition~\ref{prop:obstruction}(i) and \eqref{eq:D1}.
\end{proof}

Flatness and being the zero module satisfy (LD) and (BP). This follows from Proposition~\ref{prop:local-detection}, Lemma~\ref{lem:bp-flat}, and the embeddings as constant tuples. Since both properties are preserved under arbitrary localization, the corresponding assertions $\Trans_{\mathrm{all}}(\mathcal P)$ and $\Trans_{\mathrm{pr}}(\mathcal P)$ hold in ZF alone.

\section{Algebraic sufficient conditions and applications}\label{sec:matrix}
Starting with specific module properties such as torsion-freeness, we give algebraic sufficient conditions for the hypotheses of the main theorem and obtain characterizations of PIT in terms of these properties.

\begin{defi}\label{def:tf}
Write
\[
 \Reg(A)=\{a\in A\mid a:A\to A \text{ is injective}\}
\]
for the set of \emph{regular elements} of $A$, and $\Q(A)=\Reg(A)^{-1}A$ for the \emph{total quotient ring} of $A$. An $A$-module $M$ is \emph{torsion-free} if every $a\in\Reg(A)$ acts injectively on $M$, and \emph{divisible} if every $a\in\Reg(A)$ acts surjectively on $M$. We denote these properties by $\mathrm{TF}$ and $\mathrm{Div}$, respectively.
\end{defi}

Our definitions of torsion-free and divisible modules follow \cite{Levy1963}*{p.~132}. For torsion-freeness, see also \cite{Lam1999}*{Section~4B}. Note that divisibility is defined in a stronger sense in \cite{Lam1999}*{Definition~3.16}. In \cite{BoubaMorphic2024}, a module is called torsion-free if $T(M)=\{0\}$, where $T(M)=\{x\in M\mid\Ann_A(x)\neq0\}$. For example, $A=k[X,Y]/(XY)$ is torsion-free as an $A$-module in our sense, but not in that sense.

An $A$-module $M$ is \emph{faithful} if $\Ann_A(M)=0$. We denote this property by $\mathrm{Faith}$, and write $\RadAnn$ for the property that $\Ann_A(M)$ is a radical ideal.

For $a\in A$, denote multiplication by $a$ by $a:A\to A$ and $a:M\to M$. The four properties above can be expressed by the following conditions, each required to hold for every $a\in A$:
\begin{align*}
\mathrm{TF}:\quad & \ker(a:A\to A)=0\ \implies\ \ker(a:M\to M)=0,\\
\mathrm{Div}:\quad & \ker(a:A\to A)=0\ \implies\ \operatorname{coker}(a:M\to M)=0,\\
\mathrm{Faith}:\quad & \operatorname{Im}(a:M\to M)=0\ \implies\ \operatorname{Im}(a:A\to A)=0,\\
\RadAnn:\quad & \operatorname{Im}(a^2:M\to M)=0\ \implies\ \operatorname{Im}(a:M\to M)=0.
\end{align*}

These descriptions suggest the following general formulation.

Let $A$ be a ring and $M$ an $A$-module. For parameters $\boldsymbol a=(a_1,\ldots,a_n)\in A^n$ and $\boldsymbol m=(m_1,\ldots,m_h)\in M^h$, consider $A$-module homomorphisms of the form
\begin{equation}\label{eq:matrix-form}
 f_{\boldsymbol a,\boldsymbol m}
 =
 \begin{pmatrix}
  P(\boldsymbol a) & 0\\
  \displaystyle\sum_{j=1}^h m_j B_j(\boldsymbol a)
  & Q(\boldsymbol a)
 \end{pmatrix}
 \colon A^p\oplus M^q\longrightarrow A^r\oplus M^t.
\end{equation}
Here $P,Q,B_j$ are fixed matrices of sizes $r\times p$, $t\times q$, and $t\times p$, respectively, over the polynomial ring $\mathbb Z[X_1,\ldots,X_n]$, independent of $A,M$. The integers $n,h,p,q,r,t$ are nonnegative.

Given homomorphisms $f_0,f_1,\ldots,f_k$ of the form \eqref{eq:matrix-form} depending on common parameters $\boldsymbol a,\boldsymbol m$, and $\mathcal D_i\in\{\ker,\operatorname{coker},\operatorname{Im}\}$ ($0\le i\le k$), consider the property that
\begin{equation}\label{eq:rule}
 \bigl(\mathcal D_i(f_i)=0\quad(1\le i\le k)\bigr)
 \quad\Longrightarrow\quad \mathcal D_0(f_0)=0
\end{equation}
holds for all parameters. The domains and codomains of the $f_i$ may differ, and we allow $k=0$.

Each of the four properties above is expressed by a condition of the form \eqref{eq:rule} with $k=1$.

\begin{lem}\label{lem:matrix-stage}
Let $A$ be a ring, $M$ an $A$-module, and $R$ a nonzero Boolean ring. Consider an $A[R]$-module homomorphism of the form \eqref{eq:matrix-form},
\[
 f\colon A[R]^p\oplus M[R]^q
 \longrightarrow A[R]^r\oplus M[R]^t.
\]
Let $E$ be a finite Boolean subalgebra over which all the parameters defining $f$ are represented. For each $e\in\operatorname{At}(E)$, let
\[
 f_e\colon A^p\oplus M^q\longrightarrow A^r\oplus M^t
\]
be the homomorphism determined by the components of the parameters at $e$. Then, in ZF, for every $\mathcal D\in\{\ker,\operatorname{coker},\operatorname{Im}\}$,
\[
 \mathcal D(f)=0
 \iff
 \mathcal D(f_e)=0
 \quad(\forall e\in\operatorname{At}(E)).
\]
\end{lem}
\begin{proof}
For a finite Boolean subalgebra $F$ containing $E$, the corresponding homomorphism is
\[
 f_F=
 \prod_{u\in\operatorname{At}(F)}
 f_{\pi_{FE}(u)},
\]
and $f=\colim_{F\supseteq E}f_F$ as a homomorphism of $A$-modules. By exactness of finite products and directed colimits (both valid in ZF),
\[
\begin{aligned}
 \mathcal D(f)
 &\simeq
 \colim_{F\supseteq E}\mathcal D(f_F)\\
 &\simeq
 \colim_{F\supseteq E}
 \prod_{u\in\operatorname{At}(F)}
 \mathcal D(f_{\pi_{FE}(u)}).
\end{aligned}
\]
The transition maps on the right-hand side are injective, since they repeat components along surjections between sets of atoms. Thus if $\mathcal D(f)=0$, the product at $F=E$ is zero, and hence each $\mathcal D(f_e)$ is zero. Conversely, if every $\mathcal D(f_e)$ is zero, the product is zero at every stage.
\end{proof}

\begin{thm}\label{thm:matrix}
Suppose that ZF proves that $\mathcal P(A,M)$ is equivalent to the conjunction of a family of conditions of the form \eqref{eq:rule}, where the family (that is, the data $k$, $\mathcal D_i$, and the matrices defining the $f_i$) is a definable set independent of $A$ and $M$. Then $\mathcal P$ satisfies (LD) and (BP). Moreover, $\mathcal P$ admits an assignment of obstruction modules.
\end{thm}
\begin{proof}
First we prove (BP). Suppose $\mathcal P(A,M)$ holds, and take parameters over $A[R],M[R]$ satisfying the antecedent of one condition \eqref{eq:rule}. Represent them over a common finite Boolean subalgebra $E$. By Lemma~\ref{lem:matrix-stage}, the antecedent holds at each atom. Since $\mathcal P(A,M)$ holds, so does the consequent at each atom, and the same lemma gives the consequent over $A[R],M[R]$. Conversely, if $\mathcal P(A[R],M[R])$ holds, regarding arbitrary parameters over $A,M$ as constant tuples and applying the same lemma gives $\mathcal P(A,M)$.

Next we construct obstruction modules. Let $\Lambda(A,M)$ be the set of all pairs consisting of a condition \eqref{eq:rule} in the family and a tuple of parameters satisfying its antecedent. For each pair $\ell\in\Lambda(A,M)$, write $D_\ell$ for the module $\mathcal D_0(f_0)$ in the consequent. Set
\[
 D_{\mathcal P}(A,M):=\bigoplus_{\ell\in\Lambda(A,M)}D_\ell.
\]
Then \eqref{eq:D1} is immediate. Since localization is exact, it commutes with the formation of kernels, cokernels, and images. Thus, if $\mathcal P(A_{\mathfrak p},M_{\mathfrak p})$ holds, parameters satisfying an antecedent before localization still satisfy it after localization, and the consequent gives $(D_\ell)_{\mathfrak p}=0$. Since localization commutes with direct sums, \eqref{eq:D2} follows. By Definition--Proposition~\ref{prop:obstruction}(i), (LD) holds as well.
\end{proof}

\begin{rem}\label{rem:comaximal}
Under the hypotheses of Theorem~\ref{thm:matrix}, its proof shows more: for every multiplicative subset $S\subset A$, if $\mathcal P(S^{-1}A,S^{-1}M)$ holds, then $S^{-1}D_{\mathcal P}(A,M)=0$. Consequently, the following concrete local-global principle holds in ZF: if $s_1,\ldots,s_n\in A$ generate the unit ideal and $\mathcal P(A_{s_i},M_{s_i})$ holds for every $i$, then $\mathcal P(A,M)$ holds. Indeed, for $x\in D_{\mathcal P}(A,M)$ there is $N$ with $s_i^Nx=0$ for all $i$, and since $s_1^N,\ldots,s_n^N$ also generate the unit ideal, $x=0$. Thus these properties admit a finite local detection principle in ZF, even when the corresponding transfer assertions are equivalent to PIT (Corollary~\ref{cor:examples-PIT} below).
\end{rem}

Consequently, $\mathrm{TF}$, $\mathrm{Div}$, $\mathrm{Faith}$, and $\RadAnn$ all satisfy (LD) and (BP), and admit obstruction modules.

Explicit obstruction modules are given by
\begin{align*}
 D_{\mathrm{TF}}(A,M)&=\bigoplus_{a\in\Reg(A)}\ker(a:M\to M),\\
 D_{\mathrm{Div}}(A,M)&=\bigoplus_{a\in\Reg(A)}M/aM,\\
 D_{\mathrm{Faith}}(A,M)&=\Ann_A(M),\\
 D_{\RadAnn}(A,M)&=\bigoplus_{a\in A,\ a^2M=0}aM.
\end{align*}
For faithfulness, we use the annihilator itself instead of the direct sum in the construction of Theorem~\ref{thm:matrix}. It satisfies \eqref{eq:D2} since $\Ann_A(M)_{\mathfrak p}\subseteq\Ann_{A_{\mathfrak p}}(M_{\mathfrak p})$.

As an example involving parameters from the module, consider reduced modules \cite{LeeZhou2004}*{Definition~1.1 and Lemma~1.2}. Over a commutative ring, a module $M$ is reduced if and only if $\Ann_A(m)$ is a radical ideal for every $m\in M$, or equivalently, if $a^2m=0\implies am=0$ for every $a\in A$ and $m\in M$. Setting
\[
 f_1:A\to M,\quad x\longmapsto xa^2m,\qquad
 f_0:A\to M,\quad x\longmapsto xam,
\]
we can express this condition as
\[
 \operatorname{Im}f_1=0\quad\Longrightarrow\quad\operatorname{Im}f_0=0.
\]
By Theorem~\ref{thm:matrix}, the property of being reduced satisfies (LD) and (BP) and admits an assignment of obstruction modules. The annihilator of a reduced module is a radical ideal, but a module with a radical annihilator need not be reduced. For example, take $A=\Ftwo[X]$ and $M=A\oplus A/X^2A$. Then $\Ann_A(M)=0$, but for $m=(0,\bar 1)\in M$ we have $X^2m=0$ and $Xm\ne0$.

As an example involving more general matrices, consider the following generalization of divisibility: for every injective homomorphism $u:A^p\to A^r$ between finite free $A$-modules, the induced map
\[
 \Hom_A(u,M):\Hom_A(A^r,M)\longrightarrow\Hom_A(A^p,M)
\]
is surjective. Writing $P\in\operatorname{Mat}_{r\times p}(A)$ for the matrix of $u$, this is equivalent to requiring that
\[
 \ker(P:A^p\to A^r)=0\quad\Longrightarrow\quad
 \operatorname{coker}({}^{t}P:M^r\to M^p)=0
\]
for all $p,r$ and $P$. Restricting to $p=r=1$ recovers divisibility. For each $p,r$, regard the entries of $P$ as ring parameters. The property is then expressed by a family of conditions of the form \eqref{eq:rule}. By Theorem~\ref{thm:matrix}, it satisfies (LD) and (BP) and admits obstruction modules.

Every injective module has this property, but the converse fails in general. Indeed, let $R$ be the Boolean ring of finite and cofinite subsets of $\mathbb N$. We have $\Ftwo[R]\simeq R$, and over $\Ftwo$ the above extension property for injections between finite-dimensional vector spaces holds in ZF. By (BP), $R$ therefore has this property as an $R$-module. However, the $R$-module homomorphism from the ideal $I$ of all finite subsets to $R$ given by $x\mapsto x\cap H$, where $H$ is the set of even integers in $\mathbb N$, cannot be extended to an $R$-module homomorphism $R\to R$. If such an extension existed, the image $r\in R$ of $1$ would satisfy $\{n\}\cap r=\{n\}\cap H$ for every $n\in\mathbb N$, forcing $r=H\notin R$. Thus $R$ is not self-injective, and this is provable in ZF. Since $\Ftwo$ is self-injective in ZFC, the instance of (BP) for injectivity with $A=M=\Ftwo$ is refutable in ZFC. Hence, provided that ZF is consistent, injectivity does not satisfy (BP), and by Theorem~\ref{thm:matrix} it cannot be expressed, provably in ZF, by a family of conditions of the form \eqref{eq:rule}.

Although the vanishing of kernels, cokernels, and images is preserved under localization, new parameters satisfying the antecedent of \eqref{eq:rule} may arise after localization. We now show that $\mathrm{TF}$, $\mathrm{Div}$, $\mathrm{Faith}$, and $\RadAnn$ are not preserved under principal localization. A counterexample to preservation of torsion-freeness under localization is given in \cite{EpsteinYao2012}*{Example~3.9}. Using the same ring, we construct a torsion-free, divisible, and faithful module for which all three properties fail after a principal localization.
\begin{prop}\label{prop:ordinary-example}
In ZF there exist a ring $A$, an $A$-module $M$, and an element $f\in A$ such that $M$ is torsion-free, divisible, and faithful, but $M_f$ has none of these properties over $A_f$.
\end{prop}
\begin{proof}
Let $k=\Ftwo$ and consider the ring
\[
 A=k[[x,y,z]]/(x^2,xy,xz).
\]
We denote the residue classes of the variables by the same letters. The ring $A$ is local with maximal ideal $(x,y,z)$, every element of which annihilates the nonzero element $x$. Hence $\Reg(A)=A^\times$, so every $A$-module is torsion-free and divisible. Put
\[
 M=A/yA\oplus\bigoplus_{n\ge1}A/z^nA.
\]
As a $k$-module, $A$ decomposes as $k[[y,z]]\oplus kx$, and $z^nA=z^nk[[y,z]]$ for $n\ge1$. Comparing power series coefficients gives $\bigcap_{n\ge1}z^nA=0$. Thus $\Ann_A(M)=0$.

On inverting $z$, we have $x=0$, and every summand $A/z^nA$ vanishes. Hence
\[
 A_z\simeq k[[y,z]][1/z],\qquad M_z\simeq A_z/yA_z\simeq k[[z]][1/z]\ne0.
\]
Since $y\in\Reg(A_z)$ and $yM_z=0$, the element $y$ acts neither injectively nor surjectively on $M_z$. Also, since $y\ne0$ in $A_z$, the module $M_z$ is not faithful. Thus we may take $f=z$.
\end{proof}

\begin{example}\label{ex:radann}
Let $A=k[X,Y]$ and $M=A/Y^2A\oplus\bigoplus_{n\ge1}A/X^nA$ (we may take $k=\Ftwo$). Then $\Ann_A(M)=0$ and $A$ is an integral domain, so $\RadAnn(A,M)$ holds. On the other hand, $M_X\simeq A_X/Y^2A_X$, and $\Ann_{A_X}(M_X)=Y^2A_X$ is not a radical ideal. Thus, in ZF, $\RadAnn$ is not preserved under principal localization.
\end{example}

\begin{cor}\label{cor:examples-PIT}
Let $\mathcal P$ be any of $\mathrm{TF}$, $\mathrm{Div}$, $\mathrm{Faith}$, and $\RadAnn$. Then
\[
 \mathrm{ZF}\vdash\bigl(\PIT\iff\Trans_{\mathrm{all}}(\mathcal P)\iff\Trans_{\mathrm{pr}}(\mathcal P)\bigr).
\]
The same holds for the conjunction of any nonempty subfamily of $\mathrm{TF}$, $\mathrm{Div}$, and $\mathrm{Faith}$.
\end{cor}
\begin{proof}
By Theorem~\ref{thm:matrix}, each property satisfies (LD) and (BP). Proposition~\ref{prop:ordinary-example} and Example~\ref{ex:radann} allow us to apply Corollary~\ref{cor:ordinary-counterexample}. The conjunctions also satisfy (LD) and (BP), and Proposition~\ref{prop:ordinary-example} supplies a counterexample for each of them.
\end{proof}

\section{Total quotient rings and localization}\label{sec:fixed-main}
The characterizations of PIT obtained in the preceding section in terms of torsion-freeness and divisibility can be reformulated using total quotient rings. We first give a criterion for the preservation under localization of injectivity or surjectivity of multiplication maps associated with prescribed multiplicative subsets, and then apply it to total quotient rings.

\begin{thm}\label{thm:T-comparison}
Let $A$ be a ring, $S\subset A$ a multiplicative subset, and $B=S^{-1}A$. Let $U\subset A$ and $V\subset B$ be multiplicative subsets such that the image of $U$ in $B$ is contained in $V$. The following are equivalent over ZF.
\begin{enumerate}
\item For every $A$-module $M$ on which all elements of $U$ act injectively, all elements of $V$ act injectively on $S^{-1}M$.
\item The assertion obtained from (i) by replacing ``injectively'' with ``surjectively.''
\item The assertion obtained from (i) by replacing ``injectively'' with ``as automorphisms.''
\item The natural ring homomorphism
\[
 U^{-1}B\longrightarrow V^{-1}B
\]
is an isomorphism (in $U^{-1}B$ we invert the image of $U$ in $B$).
\end{enumerate}
\end{thm}
\begin{proof}
Put $C=U^{-1}B$. Condition (iv) is equivalent to every element of $V$ becoming a unit in $C$.

Suppose (iv) holds and take $v\in V$. There exist $b\in B$ and $u\in U$ such that $v(b/u)=1$ in $C$. Thus there is $w\in U$ such that $(w/1)vb=(wu)/1$ in $B$. Replacing $b,u$ by $(w/1)b,wu$, respectively, we may assume that $vb=u/1$ in $B$. For any $M$ satisfying the hypothesis in (i), the map $S^{-1}M\to U^{-1}(S^{-1}M)$ is injective, and $v$ acts invertibly on the target. Hence $v$ acts injectively on $S^{-1}M$. For (ii), use the fact that $u$ acts surjectively on $S^{-1}M$ together with $vb=u/1$. Combining (i) and (ii) gives (iii).

Conversely, suppose (iv) fails, and take $v\in V$ that is not a unit in $C$. Viewed as an $A$-module, $C$ is a module on which the elements of $U$ act as automorphisms, but $v$ does not act surjectively on $C=S^{-1}C$. Moreover, $C/vC$ is a nonzero $A$-module on which the elements of $U$ act as automorphisms, but $v$ does not act injectively on $S^{-1}(C/vC)=C/vC$. Thus none of (i)--(iii) holds.
\end{proof}

The case of torsion-freeness and localization at all prime ideals was treated in \cite{Ando2026}*{Theorem~6.3}. Preservation of torsion-freeness and divisibility under localization over Noetherian rings without embedded primes is proved in \cite{EpsteinYao2012}*{Lemma~3.8 and Proposition~4.7}. For an example in which the formation of total quotient rings does not commute with principal localization, see \cite{Kleiman1979}*{p.~205}. Theorem~\ref{thm:T-comparison} gives the following characterization.

\begin{cor}\label{cor:regular-comparison}
Let $A$ be a ring, $S\subset A$ a multiplicative subset, and $B=S^{-1}A$. The following are equivalent over ZF.
\begin{enumerate}
\item $\Loc^{\mathrm{TF}}_S(A)$ holds.
\item $\Loc^{\mathrm{Div}}_S(A)$ holds.
\item For every $A$-module on which all regular elements act as automorphisms, the same property holds after localization at $S$.
\item The natural ring homomorphism
\[
 S^{-1}\Q(A)\longrightarrow\Q(S^{-1}A)
\]
is an isomorphism.
\end{enumerate}
\end{cor}
\begin{proof}
Apply Theorem~\ref{thm:T-comparison} with $U=\Reg(A)$ and $V=\Reg(B)$. Since $B$ is flat over $A$, the image of $U$ is contained in $V$.
\end{proof}

Following \cite{KlinglerMcGovern2019}, we call a ring
in which every regular element is a unit
a \emph{classical ring}; equivalently, $A=\Q(A)$
(see also \cite{Lam1999}*{Proposition~11.4}). Put $B=S^{-1}A$ and let $T$ be the image of $\Reg(A)$ in $B$. Then $T\subset\Reg(B)$ and $S^{-1}\Q(A)\simeq T^{-1}B$. Since $B\to T^{-1}B$ is injective, an element $b/t\in T^{-1}B$ ($b\in B$, $t\in T$) is regular if and only if $b$ is regular in $B$ (the converse follows from exactness of localization). We thus have natural isomorphisms
\[
 \Q(S^{-1}\Q(A))\simeq\Q(T^{-1}B)\simeq\Q(B)=\Q(S^{-1}A).
\]
Consequently, Corollary~\ref{cor:regular-comparison}(iv) is equivalent to $S^{-1}\Q(A)$ being a classical ring. In particular, if $A=\Q(A)$, then $\Loc^{\mathrm{TF}}_{\Spec}(A)$ holds if and only if $A$ is locally classical, meaning that $A_{\mathfrak p}$ is classical for every $\mathfrak p\in\Spec A$ \cite{KlinglerMcGovern2019}.

\begin{cor}\label{cor:quotient}
Over ZF, PIT is equivalent to the following assertion: for every ring $A$, if $\Q(A)_{\mathfrak p}\to\Q(A_{\mathfrak p})$ is an isomorphism for every $\mathfrak p\in\Spec A$, then
\[
 S^{-1}\Q(A)\longrightarrow\Q(S^{-1}A)
\]
is an isomorphism for every multiplicative subset $S$. The equivalence also holds if the conclusion is restricted to all principal localizations $A_f$.
\end{cor}
\begin{proof}
Apply Corollary~\ref{cor:regular-comparison} to each localization and use Corollary~\ref{cor:examples-PIT}.
\end{proof}

\begin{rem}
It was shown in \cite{AndoSemi2026}*{Proposition~4.5} that $\dim\Q(A)=0$ implies $\Loc^{\mathrm{TF}}_{\Spec}(A)$. Corollary~\ref{cor:regular-comparison} yields the following extension. In ZF+PIT, if $\dim\Q(A)=0$, then both
\[
 \Loc^{\mathrm{TF}}_{\mathrm{all}}(A),\qquad
 \Loc^{\mathrm{Div}}_{\mathrm{all}}(A)
\]
hold. If $\Q(A)$ is von Neumann regular, the same conclusion holds in ZF alone.

Indeed, for any multiplicative subset $S\subset A$, put $D=S^{-1}\Q(A)$. If every regular element of $D$ is a unit, then every regular element of $S^{-1}A$ is regular in $D$, so Corollary~\ref{cor:regular-comparison} applies. Suppose $\dim\Q(A)=0$ and assume PIT. If a regular element $a$ of $D$ is not a unit, then there is a prime ideal $\mathfrak p$ containing $a$. The unique prime ideal of $D_{\mathfrak p}$ is $\mathfrak pD_{\mathfrak p}$, so by PIT, $a/1$ is nilpotent, contradicting its being regular in the nonzero ring $D_{\mathfrak p}$. On the other hand, if $\Q(A)$ is von Neumann regular, then so is $D$, and every regular element of $D$ is a unit (from $a=a^2b$ we obtain $1=ab$). Under PIT, a nonzero commutative ring is von Neumann regular if and only if it is reduced and zero-dimensional \cite{Lam1999}*{Theorem~3.71}.
\end{rem}

Fix a ring $A$. We ask whether preservation of torsion-freeness under every principal localization implies its preservation under arbitrary localization. By Corollary~\ref{cor:regular-comparison}, the same question arises for divisibility.

Let $A$ be a ring and $S\subset A$ a multiplicative subset. With the preorder $s\preceq t\iff t\in sS$, the set $S$ is a directed preordered set. We have $S^{-1}A=\colim_{s\in S}A_s$, and for $s\preceq t$ the localization map $A_s\to A_t$ sends regular elements to regular elements. There is therefore a natural comparison map
\begin{equation}\label{eq:quotient-colimit}
 \colim_{s\in S}\Q(A_s)\longrightarrow\Q(S^{-1}A).
\end{equation}
In ZFC, for $S=A\setminus\mathfrak p$ ($\mathfrak p\in\Spec A$), this map can be identified with the natural map
\[
 \mathcal K_{X,\mathfrak p}\longrightarrow\Q(A_{\mathfrak p})
\]
from the stalk of the sheaf $\mathcal K_X$ of meromorphic functions on $X=\Spec A$ to the total quotient ring of the local ring. For examples where this map is not surjective, see \cite{Kleiman1979}*{p.~204}; see also the discussion in \cite{Stacks}*{Tag~01X1}.

\begin{prop}\label{prop:quotient-colimit}
For a ring $A$ and a multiplicative subset $S\subset A$, the comparison map \eqref{eq:quotient-colimit} is injective in ZF. Moreover, the following are equivalent.
\begin{enumerate}
\item The comparison map \eqref{eq:quotient-colimit} is an isomorphism.
\item For every $a\in A$,
\begin{equation}\label{eq:regular-finite-stage}
 a/1\in\Reg(S^{-1}A)\Longrightarrow
 \exists s\in S\quad a/1\in\Reg(A_s).
\end{equation}
\item For every $a\in A$,
\begin{equation}\label{eq:reg-detection}
 S^{-1}\Ann_A(a)=0\Longrightarrow
 \exists s\in S\quad (\Ann_A(a))_s=0.
\end{equation}
\end{enumerate}
\end{prop}
\begin{proof}
To prove injectivity, suppose that the image of an element $\alpha/\beta$ of $\Q(A_s)$ ($\alpha\in A_s$, $\beta\in\Reg(A_s)$) is zero. Since the image of $\beta$ is a unit in $\Q(S^{-1}A)$ and $S^{-1}A\to\Q(S^{-1}A)$ is injective, the image of $\alpha$ in $S^{-1}A$ is zero. Thus the image of $\alpha$ in $A_t$ is zero for some $t\succeq s$, and $\alpha/\beta$ is zero in the colimit.

We now prove the equivalence of (i) and (ii). Suppose \eqref{eq:quotient-colimit} is an isomorphism. For $a/1\in\Reg(S^{-1}A)$, its inverse is represented by an element of some $\Q(A_s)$. Since the comparison map is injective, the equality expressing that this element is an inverse of $a/1$ already holds in the colimit, and hence at some stage $t\succeq s$, so $a/1$ is a unit in $\Q(A_t)$. Since $A_t\to\Q(A_t)$ is injective, $a/1\in\Reg(A_t)$. Conversely, suppose \eqref{eq:regular-finite-stage} holds. For any regular element $a/u$ of $S^{-1}A$ ($u\in S$), there is a stage $A_s$ at which $a/1$ is regular. Since $a/u$ is the image of a regular element of $A_{su}$, its inverse lies in the image of the comparison map. The image is a subring of $\Q(S^{-1}A)$ containing $S^{-1}A$ and the inverses of all regular elements of $S^{-1}A$. Since every element of $\Q(S^{-1}A)$ has the form $x\cdot y^{-1}$ with $x\in S^{-1}A$ and $y\in\Reg(S^{-1}A)$, the comparison map is surjective. Finally, by exactness of localization,
\[
 \Ann_{S^{-1}A}(a/1)=S^{-1}\Ann_A(a),\qquad
 \Ann_{A_s}(a/1)=(\Ann_A(a))_s,
\]
so (ii) and (iii) are equivalent.
\end{proof}

\begin{cor}\label{cor:principal-all-criterion}
For a ring $A$, the following are equivalent over ZF.
\begin{enumerate}
\item $\Loc^{\mathrm{TF}}_{\mathrm{all}}(A)$ holds.
\item $\Loc^{\mathrm{TF}}_{\mathrm{pr}}(A)$ holds and, for every multiplicative subset $S\subset A$, the comparison map \eqref{eq:quotient-colimit} is an isomorphism.
\item $\Loc^{\mathrm{TF}}_{\mathrm{pr}}(A)$ holds and \eqref{eq:reg-detection} holds for every multiplicative subset $S\subset A$ and every $a\in A$.
\end{enumerate}
\end{cor}
\begin{proof}
Suppose either (i) or (ii) holds. In either case $\Loc^{\mathrm{TF}}_{\mathrm{pr}}(A)$ holds. By Corollary~\ref{cor:regular-comparison}, the map $\Q(A)_s\to\Q(A_s)$ is an isomorphism for every $s\in S$. These maps are compatible with the transition maps, so taking colimits gives a natural isomorphism
\[
 S^{-1}\Q(A)\simeq\colim_{s\in S}\Q(A_s).
\]
Thus \eqref{eq:quotient-colimit} is an isomorphism if and only if $S^{-1}\Q(A)\to\Q(S^{-1}A)$ is an isomorphism, or equivalently, $\Loc^{\mathrm{TF}}_S(A)$ holds. Since $S$ is arbitrary, (i) and (ii) are equivalent. Proposition~\ref{prop:quotient-colimit} gives the equivalence of (ii) and (iii).
\end{proof}

\begin{cor}\label{cor:pcoherent}
If $\Ann_A(a)$ is finitely generated for every element $a$ of a ring $A$, then, over ZF,
\[
 \Loc^{\mathrm{TF}}_{\mathrm{pr}}(A)\iff\Loc^{\mathrm{TF}}_{\mathrm{all}}(A).
\]
In particular, this equivalence holds for coherent rings, Noetherian rings, and integral domains. Here a ring is called Noetherian if every ideal is finitely generated.
\end{cor}
\begin{proof}
Suppose $S^{-1}\Ann_A(a)=0$ and write $\Ann_A(a)=(b_1,\ldots,b_n)$. For each $b_i$, take $s_i\in S$ such that $s_ib_i=0$, and put $s=s_1\cdots s_n$. Then $s\Ann_A(a)=0$, so $(\Ann_A(a))_s=0$, and Corollary~\ref{cor:principal-all-criterion} applies.
\end{proof}
The finite generation hypothesis is equivalent to every principal ideal being finitely presented, as is seen from the exact sequence $0\to\Ann_A(a)\to A\xrightarrow{\cdot a}aA\to0$. Rings with this property are called $p$-coherent rings \cite{BakkariOmari2019}*{Remark~2.1}.

\begin{rem}\label{rem:noetherian-ZF}
The condition that every ascending sequence of ideals stabilizes should be distinguished from the finite generation condition in ZF. Dependent choice suffices for the usual proof that the former implies the latter, by constructing a strictly ascending sequence of finitely generated ideals inside an ideal that is not finitely generated. Thus, under dependent choice, Corollary~\ref{cor:pcoherent} also applies to rings satisfying this sequential ascending chain condition.
\end{rem}

\section{Principal and arbitrary localizations}\label{sec:principal}
The finite generation hypothesis in Corollary~\ref{cor:pcoherent} cannot be omitted in general: preservation of torsion-freeness under every principal localization does not imply its preservation under arbitrary localization. The following example is based on the idealization constructions in \cite{Kleiman1979}*{p.~204} and \cite{Stacks}*{Tag~01X3}. The example in \cite{Stacks}*{Tag~01X3} is the idealization of $\mathbb C[x]$ by $\bigoplus_{\alpha\in\mathbb C}\mathbb C[x]/(x-\alpha)$. This idealization is locally classical: over a maximal ideal $(x-\alpha)$, the corresponding summand survives and is annihilated by the maximal ideal of the localized base ring, so every nonunit of the localized idealization is a zero-divisor; over the zero prime, the localization is the fraction field $\mathbb C(x)$. We replace the base ring by a two-dimensional one, so that the idealized module vanishes after localization at a height-one prime ideal. For examples of classical rings whose localizations at certain prime ideals are not classical rings, see \cite{KlinglerMcGovern2019}*{Examples~3 and~6}; there, however, the localizations at maximal ideals are classical, and principal localizations are not considered.

\begin{prop}\label{prop:principal-counterexample}
In ZF there exists a ring $A$ such that every principal localization $A_f$ is a classical ring, but $A_{\mathfrak q}$ is not a classical ring for some $\mathfrak q\in\Spec A$. In particular, for this ring,
\[
 \Loc^{\mathrm{TF}}_{\mathrm{pr}}(A),\quad
 \Loc^{\mathrm{Div}}_{\mathrm{pr}}(A)
\]
hold, whereas $\Loc^{\mathrm{TF}}_{\Spec}(A)$ and $\Loc^{\mathrm{Div}}_{\Spec}(A)$ fail.
\end{prop}
\begin{proof}
Let $D=\Ftwo[X,Y]$ and denote the set of maximal ideals of $D$ by $\operatorname{Max}D$. Put
\[
 E=\bigoplus_{\mathfrak m\in\operatorname{Max}D}D/\mathfrak m
\]
and let $A=D\ast E$ be the idealization of the $D$-module $E$. Thus $A=D\oplus E$ as a $D$-module, with multiplication $(a,x)(b,y)=(ab,ay+bx)$ (for basic properties of idealizations, see \cite{KlinglerMcGovern2019}*{Theorem~8}).

First we show that $A_f$ is a classical ring for every $f=(s,x)\in A$. Since $0\oplus E$ is a square-zero ideal, inverting $f$ is equivalent to inverting $(s,0)$, and hence
\[
 A_f\simeq D_s\ast E_s,\qquad
 E_s\simeq\bigoplus_{\substack{\mathfrak m\in\operatorname{Max}D\\s\notin\mathfrak m}}D/\mathfrak m.
\]
If $s=0$, then $A_f=0$, so assume $s\ne0$. Suppose $b\in D_s$ is not a unit. Since $D_s$ is countable, there exists a maximal ideal $\mathfrak n$ containing $b$. Indeed, enumerate the elements of $D_s$, start with $bD_s$, and adjoin each successive element if and only if the resulting ideal remains proper. The union of the resulting ideals is maximal. Put $\mathfrak m=\mathfrak n\cap D$. Then $s\notin\mathfrak m$. Moreover, $D_s/\mathfrak n$ is a field that is finitely generated as an $\Ftwo$-algebra, so by Zariski's lemma it is a finite extension of $\Ftwo$ (the argument concerns only finitely many generators and requires no choice). Hence its subring $D/\mathfrak m$ is a finite integral domain and therefore a field. Thus $\mathfrak m\in\operatorname{Max}D$. By considering the $D/\mathfrak m$ summand of $E_s$, we obtain an element $0\ne u\in E_s$ with $bu=0$. Consequently, for every $v\in E_s$ we have $(b,v)(0,u)=0$, so $(b,v)$ is a zero-divisor. On the other hand, if $b$ is a unit, then so is $(b,v)$. Thus $D_s\ast E_s$ is a classical ring. In particular, $A=\Q(A)$.

Next, put $\mathfrak p=(X)\in\Spec D$ and consider $\mathfrak q=\mathfrak p\oplus E\in\Spec A$. Since $\mathfrak p$ is not maximal, $\mathfrak m\not\subset\mathfrak p$ for every $\mathfrak m\in\operatorname{Max}D$, and $(D/\mathfrak m)_{\mathfrak p}=0$. Hence $E_{\mathfrak p}=0$, so
\[
 A_{\mathfrak q}\simeq D_{\mathfrak p}\ast E_{\mathfrak p}\simeq D_{\mathfrak p}.
\]
The integral domain $D_{\mathfrak p}$ is not a field and thus is not a classical ring. By Corollary~\ref{cor:regular-comparison}, $\Loc^{\mathrm{TF}}_{\mathrm{pr}}(A)$ and $\Loc^{\mathrm{Div}}_{\mathrm{pr}}(A)$ hold. On the other hand, put $M=A/(X,0)A$. Since $A=\Q(A)$, the module $M$ is torsion-free and divisible. But $M_{\mathfrak q}\simeq D_{\mathfrak p}/XD_{\mathfrak p}\ne0$ is annihilated by the regular element $X/1$ of $A_{\mathfrak q}$, so it has neither property.
\end{proof}

In the above example, if $S=A\setminus\mathfrak q$, then $\Q(A_s)=A_s$ for every $s\in S$. Thus the comparison map \eqref{eq:quotient-colimit} identifies with
\[
 D_{\mathfrak p}\longrightarrow\Ftwo(X,Y),
\]
which is not surjective.

Given a property $\mathcal U$, we now consider the condition that $\mathcal U$ holds after every principal localization.

\begin{prop}\label{prop:principal-closure}
Suppose that $\mathcal U$ satisfies (LD) and (BP), and that for every finite family of pairs $(B_i,N_i)$ ($1\le i\le n$, $n\ge1$), where $B_i$ is a ring and $N_i$ a $B_i$-module,
\[
 \mathcal U(B_i,N_i)\quad(1\le i\le n)
 \quad\Longrightarrow\quad
 \mathcal U\left(\prod_{i=1}^n B_i,\prod_{i=1}^n N_i\right).
\]
Define $\mathcal P$ by
\[
 \mathcal P(A,M)\iff \bigl[\mathcal U(A_f,M_f)\quad(\forall f\in A)\bigr].
\]
Then the following hold in ZF.
\begin{enumerate}
\item The property $\mathcal P$ satisfies (LD) and (BP).
\item $\Pres_{\mathrm{pr}}(\mathcal P)$ holds.
\end{enumerate}
\end{prop}
\begin{proof}
We first prove (i). For (LD), assume PIT and suppose $\mathcal P(A_{\mathfrak p},M_{\mathfrak p})$ holds for every $\mathfrak p\in\Spec A$. Take $f\in A$. For $\mathfrak r\in\Spec A_f$, let $\mathfrak p$ be its contraction to $A$. Then
\[
 ((A_f)_{\mathfrak r},(M_f)_{\mathfrak r})\simeq(A_{\mathfrak p},M_{\mathfrak p}),
\]
and $\mathcal U(A_{\mathfrak p},M_{\mathfrak p})$ holds by hypothesis. By (LD) for $\mathcal U$, we obtain $\mathcal U(A_f,M_f)$. Since $f$ is arbitrary, $\mathcal P(A,M)$ holds.

Next we prove (BP). Let $R$ be a nonzero Boolean ring and suppose $\mathcal P(A,M)$ holds. Take $f\in A[R]$ and let $(f_e)_{e\in\operatorname{At}(F)}$ be its components over a finite Boolean subalgebra $F$ representing $f$. For each $e\in\operatorname{At}(F)$, put $R_e=\{r\in R\mid r\le e\}$, a nonzero Boolean ring with identity $e$. Every atom of a finite Boolean subalgebra containing $F$ lies below a unique atom of $F$. Grouping the atoms accordingly, we obtain from Definition~\ref{def:bp}
\[
 A[R]\simeq\prod_{e\in\operatorname{At}(F)}A[R_e],\qquad
 M[R]\simeq\prod_{e\in\operatorname{At}(F)}M[R_e].
\]
Under this isomorphism, $f$ corresponds to $(f_e)_e$, with each $f_e$ regarded as a constant tuple. Localization of a finite product is isomorphic to the product of the componentwise localizations. Hence Lemma~\ref{lem:bp-basic}(iii) gives
\[
 (A[R])_f\simeq\prod_e(A_{f_e})[R_e],\qquad
 (M[R])_f\simeq\prod_e(M_{f_e})[R_e].
\]
By hypothesis, $\mathcal U(A_{f_e},M_{f_e})$ holds. By (BP) for $\mathcal U$ and the hypothesis on finite products, $\mathcal U((A[R])_f,(M[R])_f)$ holds. Thus $\mathcal P(A[R],M[R])$ holds.

Conversely, suppose $\mathcal P(A[R],M[R])$ holds. For every $a\in A$, Lemma~\ref{lem:bp-basic}(iii) gives $\mathcal U((A_a)[R],(M_a)[R])$, and (BP) for $\mathcal U$ gives $\mathcal U(A_a,M_a)$. Hence $\mathcal P(A,M)$ holds.

For (ii), suppose $\mathcal P(A,M)$ holds, and take $f\in A$. For every $g/f^n\in A_f$,
\[
 ((A_f)_{g/f^n},(M_f)_{g/f^n})\simeq(A_{fg},M_{fg}).
\]
Thus $\mathcal P(A_f,M_f)$ holds, so $\Pres_{\mathrm{pr}}(\mathcal P)$ holds in ZF.
\end{proof}

In addition to satisfying the conclusions of Theorem~\ref{thm:matrix}, every property expressed by a family of conditions of the form \eqref{eq:rule} satisfies the hypothesis on finite products in Proposition~\ref{prop:principal-closure}. Indeed, if the antecedent of a condition \eqref{eq:rule} holds over a finite product, then it holds in each component. The consequent therefore holds in each component, and hence over the product.

The following theorem shows that $\Trans_{\mathrm{pr}}(\mathcal P)$ and $\Trans_{\mathrm{all}}(\mathcal P)$ can differ in logical strength.

\begin{thm}\label{thm:separate-transfer}
Let $\mathcal P$ be a property of pairs $(A,M)$ defined by one of the following conditions:
\begin{enumerate}
\item $\mathcal T(A_f,M_f)$ holds for every $f\in A$, where $\mathcal T\in\{\mathrm{TF},\mathrm{Div}\}$ is fixed.
\item $A_f$ is a classical ring for every $f\in A$.
\end{enumerate}
Then $\mathcal P$ satisfies (LD) and (BP), and
\[
 \mathrm{ZF}\vdash\Pres_{\mathrm{pr}}(\mathcal P),\qquad
 \mathrm{ZF}\vdash\neg\Pres_{\mathrm{all}}(\mathcal P).
\]
In particular, $\Trans_{\mathrm{pr}}(\mathcal P)$ holds in ZF, whereas $\Trans_{\mathrm{all}}(\mathcal P)$ is equivalent to PIT over ZF.
\end{thm}
\begin{proof}
Let $\mathcal U(A,M)$ be either $\mathcal T(A,M)$ or the property that $A$ is a classical ring. The latter is equivalent to the assertion that
\[
 \ker(a:A\to A)=0\implies\operatorname{coker}(a:A\to A)=0
\]
for every $a\in A$. Thus either choice of $\mathcal U$ is expressed by conditions of the form \eqref{eq:rule}, and Proposition~\ref{prop:principal-closure} applies. Hence $\mathcal P$ satisfies (LD) and (BP), and $\Pres_{\mathrm{pr}}(\mathcal P)$ holds in ZF.

On the other hand, for $A,M,\mathfrak q$ in the proof of Proposition~\ref{prop:principal-counterexample}, every $A_f$ is a classical ring, so $\mathcal P(A,M)$ holds. But $\mathcal U(A_{\mathfrak q},M_{\mathfrak q})$ fails. Taking $f=1$ in the definition of $\mathcal P$, we see that $\mathcal P(A_{\mathfrak q},M_{\mathfrak q})$ fails. Thus $\neg\Pres_{\mathrm{all}}(\mathcal P)$ holds in ZF. The final assertion follows from Theorem~\ref{thm:main}.
\end{proof}

In Theorem~\ref{thm:separate-transfer}, the validity of $\Pres_{\mathrm{pr}}(\mathcal P)$ is built into the definition of $\mathcal P$. This raises the following question.

\begin{question}\label{q:natural-separation}
Assume that ZF+$\neg$PIT is consistent. Is there a natural property $\mathcal P$ of modules, for instance one expressed by a single condition of the form \eqref{eq:rule} with $k=1$, that satisfies (LD) and (BP), such that
\[
 \mathrm{ZF}\vdash\Trans_{\mathrm{pr}}(\mathcal P),\qquad
 \mathrm{ZF}\nvdash\Trans_{\mathrm{all}}(\mathcal P)?
\]
By Theorem~\ref{thm:main} and the deduction theorem, these two requirements are equivalent, respectively, to
\[
 \mathrm{ZF}+\neg\PIT\vdash\Pres_{\mathrm{pr}}(\mathcal P),\qquad
 \mathrm{ZF}+\neg\PIT\nvdash\Pres_{\mathrm{all}}(\mathcal P).
\]
A sufficient (stronger) pair of requirements is $\mathrm{ZF}\vdash\Pres_{\mathrm{pr}}(\mathcal P)$ and $\mathrm{ZF}\vdash\neg\Pres_{\mathrm{all}}(\mathcal P)$, as in Theorem~\ref{thm:separate-transfer}. By Corollary~\ref{cor:examples-PIT}, none of $\mathrm{TF}$, $\mathrm{Div}$, $\mathrm{Faith}$, or $\RadAnn$ gives such a separation.
\end{question}

\subsection*{Use of AI}
The author used ChatGPT (OpenAI) in preparing and revising this manuscript, including checking mathematical proofs, English translation, language editing, and proofreading. The author takes full responsibility for the final contents.

\end{document}